\documentclass[11pt]{article}
\usepackage[margin=1in]{geometry}
\usepackage[T1]{fontenc}
\usepackage{lmodern}
\usepackage{xcolor}
\usepackage{enumitem}
\usepackage{amsmath,amssymb,amsthm}
\usepackage[hidelinks]{hyperref}
\usepackage{tikz}
\definecolor{romanred}{HTML}{8B2E2E}
\theoremstyle{definition}
\newtheorem{definition}{Definition}
\theoremstyle{plain}
\newtheorem{theorem}{Theorem}
\newtheorem{proposition}[theorem]{Proposition}
\newtheorem{corollary}[theorem]{Corollary}
\theoremstyle{remark}
\newtheorem{remark}[theorem]{Remark}

\title{Cost-Constrained Roman Reinforcement in Graphs: Fundamental Properties and Extremal Results}
\author{Leonard M. Paleta}

\author{
	Leonard M. Paleta\\[4pt]
	\small University of Southern Mindanao, Philippines\\
	\small \texttt{lmpaleta@usm.edu.ph}
}

\date{}

\begin{document}
	\maketitle
	
	\begin{abstract}
	We study the least cost of adding permitted nonedges to decrease the Roman domination number of a graph. For a fixed set of vertices labeled $2$, the optimum is a sum of the cheapest connection costs for distinct uncovered vertices. This formula yields a closed-neighborhood expression for classical Roman reinforcement. Every inclusion-minimal successful set forms a star forest and can be made uniquely optimal by a suitable choice of positive costs. For connected graphs of order $n$ admitting reinforcement, the difference between the largest and smallest cardinalities of these sets is at most $n-3$. A tree attains the bound for every $n\ge5$. When the classical reinforcement number equals the maximum degree $\Delta$, a price ratio of at most $1+1/\Delta$ guarantees a minimum-cost solution of minimum cardinality under unrestricted permissions. The threshold is sharp for each $\Delta\ge3$. We also determine the cost for complete multipartite graphs and square-page books.
	\end{abstract}


	\section{Introduction and related literature}
	A Roman dominating function on a graph $G$ assigns labels in $\{0,1,2\}$ to the vertices so that every vertex labeled $0$ has a neighbor labeled $2$. Its weight is the sum of its labels. The least possible weight is the Roman domination number $\gamma_R(G)$~\cite{cockayne2004}.

	\paragraph{Novelty and scope.}
	Classical Roman reinforcement minimizes the number of edges whose addition decreases the Roman domination number~\cite{ebadi2010,rad2011}. We allow only a prescribed set $A\subseteq E(\overline{G})$ of nonedges and assign each permitted edge $e\in A$ a positive purchase cost $c(e)$. For $\gamma_R(G)>2$, the \emph{cost-constrained Roman reinforcement number} $\rho_R(G;A,c)$ is the minimum total cost of a set $F\subseteq A$ satisfying $\gamma_R(G+F)<\gamma_R(G)$. We set this minimum equal to $+\infty$ if no such set exists. When $\gamma_R(G)\leq 2$, both $\rho_R(G;A,c)$ and the classical Roman reinforcement number $r_R(G)$ are zero by convention~\cite{rad2011}. Thus, for the constant unit cost $\mathbf{1}$,
	\[
		\rho_R(G;E(\overline{G}),\mathbf{1})=r_R(G).
	\]
	The optimum depends on which edges are permitted and how costs are distributed among them. A minimum-cost reinforcement need not have minimum cardinality, and restrictions on the permitted edges may make reinforcement infeasible.

	The distinction between minimum cardinality and minimum cost raises a structural question. Which successful sets can occur as unique optima when the prices vary? We show that these are precisely the inclusion-minimal successful sets. Their cardinalities measure how far an optimal purchase can depart from a smallest reinforcement.
	\subsection{The effect of permissions and costs}
	Consider two $4$-cycles $uvy_1x_1u$ and $uvy_2x_2u$ sharing only the edge $uv$. Labeling $u,v$ by $2$ and the other vertices by $0$ gives weight four. A weight of at most three would require a vertex of degree at least four, whereas the maximum degree is three. Adding $uy_1$ suffices. Now price $x_1x_2$ and $x_1y_2$ at one each and every other nonedge at three. Neither cheap edge alone raises the maximum degree, but together they give $x_1$ degree four. Thus the minimum cost is two and every successful single edge costs three.
	
	The placement of the two cheap edges matters even when the graph and the multiset of prices are fixed. Compare
	\[
	A_1=\{x_1x_2,x_1y_2\},\qquad A_2=\{x_1x_2,y_1y_2\}.
	\]
	For $i\in\{1,2\}$, let $c_i$ assign price one to $A_i$ and three to every other nonedge. The edges of $A_2$ are disjoint and all four endpoints have degree two in $G$. Hence $\Delta(G+A_2)=3$, so no subset of $A_2$ succeeds. The edge $uy_1$ still succeeds at price three. Thus
	\[
	\rho_R(G;E(\overline G),c_1)=2,\qquad
	\rho_R(G;E(\overline G),c_2)=3.
	\]
	If only the two cheap edges are permitted, the corresponding unit-cost optima are $2$ and $+\infty$. Consequently, even complete knowledge of $G$ and the price multiset leaves the optimum undetermined unless the prices are associated with their edges. Likewise, the number of permitted edges alone cannot decide feasibility.
	
	\subsection{Related literature}
	For a graph of order $n$ satisfying $\gamma_R(G)=2\gamma(G)\ge4$, where $\gamma(G)$ is the domination number, Jafari Rad and Sheikholeslami~\cite[Theorem~16]{rad2011} obtained $r_R(G)=n-M(G)-1$. Here $M(G)$ is the largest number of vertices in the closed neighborhood of a set of at most $\gamma_R(G)/2-1$ vertices. Jafari Rad and Krzywkowski~\cite[Theorem~7]{jk} characterized the connected graphs with $\Delta(G)\ge2$ and $\gamma_R(G)\ge4$ for which $r_R(G)=\Delta(G)$. For this extremal class, Theorem~\ref{thm:delta-price} determines when a bound on the price ratio guarantees a minimum-cost solution with exactly $\Delta(G)$ edges.
	
	The neighborhood count in the first result records how many vertices remain outside the closed neighborhood. Their identities matter once permissions and prices vary. In the preceding example, $u$ and $v$ each have a larger closed neighborhood than $x_1$, yet the least expensive augmentation uses $x_1$. Corollary~\ref{cor:unit-formula} recovers a cardinality formula for all graphs with $\gamma_R(G)>2$ by optimizing separately over the possible numbers of vertices labeled $2$.
	
	Chellali et al.~\cite[Section~3.4]{surveyIV} survey reinforcement for double, restrained and quasi-total Roman domination. These variants change the conditions on admissible labelings. We retain the original Roman condition and restrict the edges available for purchase. Dehgardi et al.~\cite{dehgardi2014digraph} study the corresponding cardinality problem for directed graphs, where an added arc provides support in one direction.
	
	Ghaffari-Hadigheh~\cite{ghaffari2020} considers the costs of positioning resources at vertices and deploying them along edges. In the present problem, an existing adjacency costs nothing, a permitted nonedge incurs its purchase price, and a forbidden nonedge cannot be used. The original Roman domination number fixes the weight limit for the augmented graph. For a prescribed number of vertices labeled $2$, this gives an assignment problem related to $k$-median with outliers~\cite{dengzhang}. The allowable number of unserved vertices varies with the number of selected centers, and the connection costs need not satisfy the triangle inequality.

	\section{Preliminaries and fundamental properties}
	All graphs are finite, simple, and undirected unless explicitly described as digraphs; they need not be connected. Write $V(G)$ and $E(G)$ for the vertex and edge sets. The complement $\overline G$ has vertex set $V(G)$ and an edge between each pair of distinct nonadjacent vertices of $G$. For $F\subseteq E(\overline G)$, the augmented graph is $G+F=(V(G),E(G)\cup F)$.
	
	For $v\in V(G)$, the open neighborhood is $N_G(v)=\{u\in V(G):uv\in E(G)\}$, the closed neighborhood is $N_G[v]=N_G(v)\cup\{v\}$, and $\deg_G(v)=|N_G(v)|$. When $V(G)\neq\varnothing$, put $\Delta(G)=\max_{v\in V(G)}\deg_G(v)$. A vertex is universal if it is adjacent to every other vertex. For $S\subseteq V(G)$, put $N_G[S]=S\cup\bigcup_{v\in S}N_G(v)$. A dominating set is a set $D\subseteq V(G)$ with $N_G[D]=V(G)$, and its minimum cardinality is the domination number $\gamma(G)$. The join $G\vee H$ is obtained from disjoint copies of $G$ and $H$ by adding all edges between their vertex sets. The following definitions fix the Roman domination and reinforcement terminology used throughout.
	
	\subsection{Basic definitions}
	\begin{definition}[Roman domination and reinforcement]
		Let $G$ be a finite simple graph. A Roman dominating function is a labeling $f:V(G)\to\{0,1,2\}$ such that every vertex labeled $0$ has a neighbor labeled $2$. Its weight is $\omega(f)=\sum_{v\in V(G)}f(v)$, and the Roman domination number $\gamma_R(G)$ is the least weight of such a function. For $i\in\{0,1,2\}$, write $V_i(f)=\{v\in V(G):f(v)=i\}$. The graph with no vertices has $\gamma(G)=\gamma_R(G)=0$. The Roman reinforcement number $r_R(G)$ is the minimum number of new edges that can be added to lower $\gamma_R(G)$; by convention, $r_R(G)=0$ when $\gamma_R(G)\leq 2$ \cite{rad2011}.
	\end{definition}
	
	\subsection{Cost-constrained Roman reinforcement}
	Let $\mathcal I$ be the class of triples $(G,A,c)$ where $G$ is a finite simple graph, $A\subseteq E(\overline G)$ is the set of permitted nonedges, and $c$ assigns a positive cost to each edge in $A$. For a Roman dominating function $f$ on $G$, the notation is
	\[
	\begin{aligned}
	f &: V(G)\to\{0,1,2\} &&\text{Roman dominating function},\\
	c &: A\to\mathbb R_{>0} &&\text{edge-cost function},\\
	\rho_R &: \mathcal I\to[0,+\infty] &&\text{cost-constrained reinforcement parameter}.
	\end{aligned}
	\]
	
	\begin{definition}[Cost-constrained Roman reinforcement number]
		The parameter $\rho_R$ assigns to each instance $(G,A,c)\in\mathcal I$ its \emph{cost-constrained Roman reinforcement number} $\rho_R(G;A,c)$. Let $\mathcal F_R(G;A)$ denote the family of successful edge sets, given by
		\[
		\mathcal{F}_R(G;A)=\{F\subseteq A:\gamma_R(G+F)<\gamma_R(G)\}.
		\]
		If $\gamma_R(G)>2$ and $\mathcal{F}_R(G;A)\neq\varnothing$, define
		\[
		\rho_R(G;A,c)=\min_{F\in\mathcal{F}_R(G;A)}\sum_{e\in F}c(e).
		\]
	\end{definition}
	
	\begin{remark}[Boundary values]
		By the standard Roman reinforcement convention, set $\rho_R(G;A,c)=0$ when $\gamma_R(G)\leq2$ \cite{rad2011}. If $\gamma_R(G)>2$ and $\mathcal{F}_R(G;A)=\varnothing$, set $\rho_R(G;A,c)=+\infty$, corresponding to the extended-real convention $\min\varnothing=+\infty$.
	\end{remark}
	\begin{remark}[Unrestricted unit-cost case]
		If every missing edge is permitted and each has cost $1$, then $\rho_R(G;E(\overline{G}),\mathbf{1})=r_R(G)$, where $\mathbf{1}$ is the constant unit edge-cost function. For $\gamma_R(G)>2$, Corollary~\ref{cor:unit-formula} expresses this number as a minimum over the possible sets of vertices labeled $2$.
	\end{remark}
	\subsection{Preliminary properties}
	Jafari Rad and Sheikholeslami observed that a minimum-cardinality successful edge set lowers $\gamma_R$ by exactly one \cite[Observation~1]{rad2011}. The same conclusion holds for minimum cost under positive prices.
	
	\begin{proposition}[Dependence on permissions and costs]\label{prop:costs}
		Let $A_1\subseteq A_2\subseteq E(\overline G)$ and let
		$c_i:A_i\to\mathbb R_{>0}$ satisfy $c_2(e)\le c_1(e)$ for every
		$e\in A_1$. Then
		\[
		\rho_R(G;A_2,c_2)\le\rho_R(G;A_1,c_1).
		\]
		For fixed $G$ and $A$, put $\rho(c)=\rho_R(G;A,c)$ for
		$c\in\mathbb R_{>0}^{A}$. If $\gamma_R(G)\le2$, then $\rho\equiv0$.
		Suppose $\gamma_R(G)>2$. If $\mathcal F_R(G;A)=\varnothing$, then
		$\rho\equiv+\infty$. If $\mathcal F_R(G;A)\ne\varnothing$, then
		$\rho$ is finite on $\mathbb R_{>0}^{A}$ and is piecewise linear,
		concave, coordinatewise nondecreasing and positively homogeneous
		of degree one.
		
		In all cases, for all positive cost vectors $c,c'$ and $\lambda>0$,
		\[
		\rho(\lambda c)=\lambda\rho(c),\qquad
		\rho(c+c')\ge\rho(c)+\rho(c').
		\]
		In particular, under coordinatewise inequalities,
		\[
		c\le c'\le\lambda c
		\quad\Longrightarrow\quad
		\rho(c)\le\rho(c')\le\lambda\rho(c).
		\]
		These identities and inequalities use $\lambda(+\infty)=+\infty$.
	\end{proposition}
	\begin{proof}
		If $\gamma_R(G)\le2$, the value is identically zero by convention.
		Suppose $\gamma_R(G)>2$. Every successful subset of $A_1$ remains
		successful in $A_2$ at no greater cost. Taking minima gives the
		first inequality, including the case of an empty family in $A_1$.
		
		Fix $A$. If $\mathcal F_R(G;A)$ is empty, $\rho$ is identically
		$+\infty$ and the displayed comparisons hold. Otherwise, put
		$L_F(c)=\sum_{e\in F}c(e)$ for each $F\in\mathcal F_R(G;A)$.
		Then $\rho(c)=\min_F L_F(c)$ is the minimum of finitely many linear
		functions with nonnegative coefficients. It is therefore piecewise
		linear, coordinatewise nondecreasing and positively homogeneous.
		For $0\le t\le1$ and each successful $F$,
		\[
		L_F(tc+(1-t)c')=tL_F(c)+(1-t)L_F(c')
		\ge t\rho(c)+(1-t)\rho(c').
		\]
		Minimizing over $F$ proves concavity. Taking $t=1/2$ and using
		homogeneity gives superadditivity. Finally, $c\le c'\le\lambda c$
		implies $\rho(c)\le\rho(c')\le\rho(\lambda c)=\lambda\rho(c)$.
	\end{proof}
	
	\begin{proposition}[A minimum-cost reinforcement lowers $\gamma_R$ by one]\label{prop:drop}
		Suppose $\gamma_R(G)>2$ and $\rho_R(G;A,c)<+\infty$. If $F^*\subseteq A$ attains the minimum in the definition of $\rho_R$, then
		\[
		\gamma_R(G+F^*)=\gamma_R(G)-1.
		\]
	\end{proposition}
	\begin{proof}
		Because every edge has positive cost, no edge can be removed from $F^*$ while keeping the decrease: otherwise the remaining set would have smaller total cost. Thus $F^*\setminus\{e\}$ does not lower $\gamma_R(G)$ for any $e\in F^*$, and so $\gamma_R(G+(F^*\setminus\{e\}))=\gamma_R(G)$. Adding one edge can lower the Roman domination number by at most one. Indeed, take a minimum Roman dominating function after that edge is added. If it stops being valid when the edge is removed, the edge must have been the only support for one endpoint labeled $0$ from the other endpoint labeled $2$; changing that $0$ to $1$ gives a valid function at a cost of one extra unit. It follows that $\gamma_R(G+F^*)\geq\gamma_R(G)-1$. Since $F^*$ does lower the parameter and the values are integers, equality follows.
	\end{proof}
	
	\begin{proposition}[Exact criterion for infinity]\label{prop:infty}
		For a finite simple graph $G$, a permitted edge set $A\subseteq E(\overline G)$, and finite positive costs $c:A\to\mathbb{R}_{>0}$,
		\[
		\rho_R(G;A,c)=+\infty
		\quad\Longleftrightarrow\quad
		\gamma_R(G)>2\ \text{ and }\ \gamma_R(G+A)=\gamma_R(G).
		\]
	\end{proposition}
	\begin{proof}
		Adding edges cannot increase the Roman domination number, since every Roman dominating function that works before the addition still works afterward. If some $F\subseteq A$ lowers $\gamma_R(G)$, then adding the rest of $A$ cannot undo that decrease, so $\gamma_R(G+A)<\gamma_R(G)$. Conversely, if $\gamma_R(G+A)<\gamma_R(G)$, choosing $F=A$ is a successful choice in the definition and has finite total cost. Thus, when $\gamma_R(G)>2$, the value is infinite exactly when adding every permitted edge still leaves the Roman domination number unchanged. When $\gamma_R(G)\leq 2$, the definition assigns value $0$.
	\end{proof}
	
	\subsection{Disjoint unions}
	
	To distinguish an impossible decrease from the boundary value zero, put
	\[
	\widehat{\rho}_R(G;A,c)=
	\min_{F\in\mathcal F_R(G;A)}\sum_{e\in F}c(e),
	\qquad \min\varnothing=+\infty.
	\]
	This agrees with $\rho_R(G;A,c)$ when $\gamma_R(G)>2$.
	For $\gamma_R(G)\le2$, the value of $\widehat{\rho}_R$ is $+\infty$:
	every graph of order at least two has Roman domination number at
	least two, and graphs of smaller order have no nonedges.
	
	\begin{proposition}[Disjoint unions]\label{prop:disjoint-unions}
		Let $G$ have components $G_1,\ldots,G_t$, $t\ge1$, and suppose
		each edge of $A$ has both endpoints in one component. Put
		$A_i=A\cap E(\overline{G_i})$, $c_i=c|_{A_i}$ and
		$\Gamma_i=\gamma_R(G_i)$. Then
		\[
		\widehat{\rho}_R(G;A,c)
		=\min_{1\le i\le t}\widehat{\rho}_R(G_i;A_i,c_i)
		=\min_{\substack{1\le i\le t\\ \Gamma_i\ge3}}
		\rho_R(G_i;A_i,c_i).
		\]
		If $\gamma_R(G)\ge3$, the same formula holds with $\rho_R(G;A,c)$
		on the left.
	\end{proposition}
	\begin{proof}
		For $F\subseteq A$, let $F_i=F\cap A_i$. A Roman dominating
		function on $G+F$ restricts to one on each $G_i+F_i$, since no
		edge joins different components. Conversely, the union of minimum
		functions on these graphs is Roman dominating on $G+F$. Applying
		this also to $F=\varnothing$ gives
		\[
		\gamma_R(G)-\gamma_R(G+F)
		=\sum_{i=1}^t\bigl(\Gamma_i-\gamma_R(G_i+F_i)\bigr).
		\]
		Each summand is nonnegative. Thus $F$ succeeds precisely when some
		$F_i$ succeeds on $G_i$. In that case $F$ costs at least the
		minimum of the component costs. Conversely, any successful set in
		one component succeeds on $G$ at the same cost. If none exists,
		both sides are infinite. Omitting the components with $\Gamma_i\le2$
		gives the second equality.
	\end{proof}
	
	\begin{remark}
		For $G=K_2\cup K_2$, we have $\gamma_R(G)=4$, but neither component
		admits an improvement. With no permitted edge between components,
		$\rho_R(G;A,c)=+\infty$ although each component has conventional
		value zero. Permitting one edge between the components produces
		$P_4$, whose Roman domination number is three. Thus the restriction
		on $A$ is necessary.
	\end{remark}
	
	\section{Exact optimization and structural characterization}
	Let $n=|V(G)|$ and $\Gamma=\gamma_R(G)>2$. For $S\subseteq V(G)$ put
	\[
	D(S)=V(G)\setminus N_G[S],\qquad
	d_S(x)=\min\{c(xy):y\in S,\ xy\in A\}\quad (x\in D(S)).
	\]
	An empty minimum is $+\infty$. Write $d_1(S)\le\cdots\le d_{|D(S)|}(S)$ for these costs in increasing order, allowing ties.
	
	\begin{theorem}\label{sorted}
		For $1\le |S|\le\lfloor(\Gamma-1)/2\rfloor$, put
		$k(S)=2|S|+|D(S)|-\Gamma+1$. Then
		\[
		\rho_R(G;A,c)=
		\min_{1\le |S|\le\lfloor(\Gamma-1)/2\rfloor}
		\sum_{j=1}^{k(S)}d_j(S).
		\]
	\end{theorem}
	\begin{proof}
		Labeling $S$ by $2$, $D(S)$ by $1$ and the remaining vertices by $0$ gives
		$\Gamma\le 2|S|+|D(S)|$. Thus $1\le k(S)\le |D(S)|$ in the indicated range.
		
		A Roman dominating function of weight at most $\Gamma-1$ on an augmentation must have a nonempty set $S$ of vertices labeled $2$, since $\Gamma\le n$ and without a $2$ every vertex must receive $1$. At most $\Gamma-1-2|S|$ vertices of $D(S)$ can receive $1$. The other vertices of $D(S)$ require distinct added edges to $S$, giving the stated lower bound for this $S$.
		
		If the sum is finite, choose the $k(S)$ vertices realizing its terms and add a cheapest permitted edge from each to $S$. Assign $1$ to the remaining vertices of $D(S)$, $2$ to $S$ and $0$ elsewhere. Each zero has a neighbor in $S$ and the weight is $\Gamma-1$. If every sum is infinite, the lower bound excludes every augmentation.
	\end{proof}
	
	\begin{corollary}[Structure of inclusion-minimal successful sets]\label{cor:star-forest}
		Let $\Gamma=\gamma_R(G)>2$ and let $F\subseteq A$ be an
		inclusion-minimal successful set. For any minimum Roman dominating
		function $f$ on $G+F$, put $S=V_2(f)$. Then
		\[
		F=\{x u_x:x\in D(S)\cap V_0(f)\},\qquad u_x\in S,
		\quad\text{and}\quad |F|=k(S).
		\]
		Consequently, the nontrivial components of $(V(G),F)$ are at most
		$\lfloor(\Gamma-1)/2\rfloor$ stars with centers in $S$ and distinct
		leaves in $D(S)$. In particular, this holds for every minimum-cost
		reinforcement.
	\end{corollary}
	\begin{proof}
		Since $\omega(f)<\Gamma\le n$, some vertex has label $0$, so
		$1\le |S|\le\lfloor(\Gamma-1)/2\rfloor$. Each
		$x\in D(S)\cap V_0(f)$ has no neighbor in $S$ in $G$.
		Choose one edge $xu_x\in F$ with $u_x\in S$ for each such $x$,
		and let $F'$ consist of the chosen edges. Every other zero already
		has a neighbor in $S$ in $G$. Thus $f$ is Roman dominating on
		$G+F'$, and inclusion-minimality gives $F'=F$.
		
		The chosen edges have distinct endpoints outside $S$ and no edge
		joins two vertices of $S$. Hence each nontrivial component is a star
		with exactly one vertex in $S$. The counting
		argument in Theorem~\ref{sorted} gives $|F|\ge k(S)$. If $|F|>k(S)$, retain any $k(S)$ edges
		of $F$. Assign $2$ to $S$, $1$ to the vertices of $D(S)$ not incident
		with a retained edge, and $0$ elsewhere. Every zero has a neighbor
		in $S$, and the weight is $2|S|+|D(S)|-k(S)=\Gamma-1$, contradicting
		inclusion-minimality. Finally, positive costs make every minimum-cost
		reinforcement inclusion-minimal.
	\end{proof}
	
	\begin{corollary}[Local feasibility criterion]\label{cor:local-feasibility}
		Let $\Gamma=\gamma_R(G)>2$. For $S\subseteq V(G)$, put
		\[
		B_A(S)=\{v\in D(S):uv\in A\text{ for some }u\in S\}.
		\]
		Then $\rho_R(G;A,c)<+\infty$ if and only if there exists
		$S\subseteq V(G)$ such that
		\[
		1\le |S|\le\lfloor(\Gamma-1)/2\rfloor
		\quad\text{and}\quad |B_A(S)|\ge k(S).
		\]
		In particular, if $\Gamma\in\{3,4\}$ and
		$A_G(x)=\{e\in A:x\in e\}$, then
		\[
		\rho_R(G;A,c)<+\infty
		\quad\Longleftrightarrow\quad
		\max_{x\in V(G)}\bigl(\deg_G(x)+|A_G(x)|\bigr)\ge n+2-\Gamma.
		\]
	\end{corollary}
	\begin{proof}
		For fixed $S$ in the stated range, $d_S(v)$ is finite precisely
		when $v\in B_A(S)$. Thus exactly $|B_A(S)|$ entries of the sorted
		list are finite, even if several permitted edges join the same
		vertex to $S$. The first $k(S)$ entries have finite sum if and
		only if $|B_A(S)|\ge k(S)$. Theorem~\ref{sorted} gives the equivalence.
		
		If $\Gamma\in\{3,4\}$, only singletons are admissible.
		For $S=\{x\}$, the permitted edges at $x$ have distinct other
		endpoints outside $N_G[x]$. Hence $|B_A(S)|=|A_G(x)|$ and
		\[
		k(S)=2+(n-1-\deg_G(x))-\Gamma+1=n+2-\Gamma-\deg_G(x).
		\]
		Substitution gives the degree criterion.
	\end{proof}
	
	Given $\Gamma\in\{3,4\}$, counting the incidences of edges in $E(G)$
	and $A$ tests feasibility in $O(n+|E(G)|+|A|)$ time from edge lists.
	Neither the costs nor $\gamma_R(G+A)$ are needed.
	
	\begin{corollary}\label{cor:xp}
		For $t=\lfloor\Gamma/2\rfloor$ the value can be computed in
		$O(n^2\sum_{i=0}^{t}\binom ni)$ arithmetic and comparison operations, including the computation of $\Gamma$.
	\end{corollary}
	\begin{proof}
		For fixed $S$ the least original weight with $V_2=S$ is $2|S|+|D(S)|$, since every vertex of $D(S)$ must receive $1$. Start with the all-one bound $n$ and inspect sets in increasing cardinality, updating the best weight. Stop before size $i$ if $2i$ is at least the current best weight. No later set can improve it, and no size above $t$ is needed since an optimal labeling uses at most $t$ vertices labeled $2$. A second pass evaluates Theorem~\ref{sorted}. Scanning the adjacency and cost matrices and sorting at most $n$ costs takes $O(n^2)$ operations per set.
	\end{proof}
	
	\paragraph{Relation to median problems with outliers.}
	For $x,y\in V(G)$ set $w(x,y)=0$ if $x=y$ or $xy\in E(G)$, set $w(x,y)=c(xy)$ if $xy\in A$, and put $w(x,y)=+\infty$ otherwise. For each integer $p$ with $1\le p\le\lfloor(\Gamma-1)/2\rfloor$, let $q_p=\Gamma-1-2p$. The contribution of sets of size $p$ in Theorem~\ref{sorted} is
	\[
	\min_{\substack{S,T\subseteq V(G)\\ |S|=p,\ |T|=n-q_p}}
	\ \sum_{x\in T}\min_{y\in S} w(x,y).
	\]
	Indeed, for fixed $S$, the vertices of $N_G[S]$ have zero cost. Since $|D(S)|>q_p$, an optimal choice of $T$ retains all of $N_G[S]$ and the $|D(S)|-q_p$ cheapest remaining vertices. The omitted vertices receive label $1$. This is the service objective of $p$-median with outliers \cite[Section~1]{dengzhang}, with a prescribed relation between $p$ and $q_p$. The costs need not be metric. On a three-vertex path the two consecutive pairs have cost zero, while the endpoints have positive or infinite connection cost.

	\subsection{A closed formula for unrestricted Roman reinforcement}
	
	For $1\le s\le n$, let
	\[
	M_s(G)=\max\{|N_G[S]|:S\subseteq V(G),\ |S|=s\}.
	\]
	\begin{corollary}[Exact unit-cost formula]\label{cor:unit-formula}
		Let $G$ have order $n$, let $\Gamma=\gamma_R(G)>2$, and put
		$p=\lfloor(\Gamma-1)/2\rfloor$. If all nonedges are permitted at unit cost, then
		\[
		\boxed{\begin{aligned}
				r_R(G)
				&=\min_{\substack{S\subseteq V(G)\\1\le |S|\le p}}
				\bigl(2|S|+|V(G)\setminus N_G[S]|-\Gamma+1\bigr)\\
				&=n+1-\Gamma-\max_{1\le s\le p}\bigl(M_s(G)-2s\bigr).
		\end{aligned}}
		\]
	\end{corollary}
	\begin{proof}
		For each admissible $S$, every $x\in V(G)\setminus N_G[S]$ can be
		joined to any vertex of $S$ at cost one. Thus $d_j(S)=1$ for
		$1\le j\le k(S)$, and the sum in Theorem~\ref{sorted} equals
		$k(S)=2|S|+|V(G)\setminus N_G[S]|-\Gamma+1$.
		Minimizing over $S$ gives the first equality. For fixed $|S|=s$,
		the least value of $k(S)$ is $n+1-\Gamma+2s-M_s(G)$.
		Minimizing over $1\le s\le p$ gives the second equality.
	\end{proof}
	
	\paragraph{Comparison with the classical neighborhood formula.}
	Suppose $\Gamma=2\gamma(G)=2q\ge4$. Then $p=q-1$. Any set of fewer than $p$ vertices extends to a $p$-set without losing any vertex of its closed neighborhood. Hence $M(G)=M_p(G)$ in~\cite[Theorem~16]{rad2011}. The term of Corollary~\ref{cor:unit-formula} corresponding to $s=p$ is
	\[
	n+1-2q+2(q-1)-M_{q-1}(G)=n-M(G)-1.
	\]
	The cited theorem identifies this value with $r_R(G)$ on that class. The contribution of the size-indexed expression is its validity without the Roman graph hypothesis. For example, on $P_4$ a central vertex labeled $2$ and its unique nonneighbor labeled $1$ give weight three. No vertex is universal, and the two central vertices dominate the path. Thus $\Gamma=3<2\gamma(P_4)=4$. Here $p=1$, $M_1(P_4)=3$, and the formula gives $r_R(P_4)=4+1-3-(3-2)=1$.
	
	For connected graphs with $\Gamma>2$, the following criterion agrees
	with Jafari Rad and Sheikholeslami~\cite[Theorem~2]{rad2011}.
	Indeed, a connected graph of order at least three has a vertex of
	degree at least two, so labeling it $2$, its neighbors $0$ and all
	other vertices $1$ gives weight at most $n-1$. Every minimum function
	therefore uses label $2$. In contrast, on an edgeless graph of order
	$n\ge3$ the unique minimum function is constant $1$, and
	$M_s(G)=s$ gives $r_R(G)=2$ by Corollary~\ref{cor:unit-formula}.
	
	\begin{corollary}\label{cor:unit-one}
		If $\gamma_R(G)>2$, then $r_R(G)=1$ if and only if some minimum
		Roman dominating function on $G$ uses both labels $1$ and $2$.
	\end{corollary}
	\begin{proof}
		If $r_R(G)=1$, choose a maximizing $s$ in
		Corollary~\ref{cor:unit-formula} and an $s$-set $S$ attaining $M_s(G)$.
		Then $2s+|D(S)|=\Gamma$ and $|D(S)|=\Gamma-2s\ge1$.
		Assigning $2$ to $S$, $1$ to $D(S)$ and $0$ elsewhere gives the
		required minimum function.
		
		Conversely, let $f$ be such a function and choose $x\in V_1(f)$
		and $y\in V_2(f)$. If $xy\in E(G)$, changing $f(x)$ to $0$
		would contradict minimal weight. Adding the nonedge $xy$ permits
		this change while preserving support for every original zero.
		Thus one edge suffices, and the empty set cannot lower $\Gamma$.
	\end{proof}
	
	\section{Bounds and extremal characterizations}
	\subsection{General upper and lower bounds}\label{sec:general-bounds}
	
	Let $\Gamma=\gamma_R(G)\ge3$, $n=|V(G)|$, $\Delta=\Delta(G)$ and
	$p=\lfloor(\Gamma-1)/2\rfloor$. Define the permitted reinforcement number by
	\[
	r_R(G;A)=\min\{|F|:F\in\mathcal F_R(G;A)\}
	=\rho_R(G;A,\mathbf 1),
	\]
	with value $+\infty$ if no permitted set succeeds. Thus
	$r_R(G)\le r_R(G;A)$, with equality when all nonedges are permitted.
	For $A\ne\varnothing$, let $c_{\min}$ and $c_{\max}$ denote the
	least and greatest costs on $A$.
	
	\begin{theorem}\label{thm:general-bounds}
		If $\Delta\ge1$, then
		\[
		\max\left\{1,\left\lceil n-\frac{(\Gamma-1)(\Delta+1)}{2}\right\rceil\right\}
		\le r_R(G)\le n+2-\Gamma-\Delta.
		\]
		If $\Delta=0$, then $r_R(G)=2$.
		For $x\in V(G)$ put $b_x=n+2-\Gamma-\deg_G(x)$ and let
		$\tau_{b_x}(x)$ be the sum of the $b_x$ least costs of permitted
		edges incident with $x$, or $+\infty$ if fewer than $b_x$ exist. Then
		\[
		\rho_R(G;A,c)\le\min_{x\in V(G)}\tau_{b_x}(x).
		\]
		For every nonempty $A$,
		\[
		\boxed{c_{\min}r_R(G;A)\le\rho_R(G;A,c)\le c_{\max}r_R(G;A).}
		\]
		In particular, if $\Delta\ge1$ and $A\ne\varnothing$, then
		\[
		\rho_R(G;A,c)\ge c_{\min}
		\max\left\{1,\left\lceil n-\frac{(\Gamma-1)(\Delta+1)}{2}\right\rceil\right\}.
		\]
	\end{theorem}
	\begin{proof}
		For $1\le s=|S|\le p$, the inequality $|N_G[S]|\le s(\Delta+1)$ gives
		\[
		k(S)=n+1-\Gamma+2s-|N_G[S]|
		\ge n+1-\Gamma-s(\Delta-1).
		\]
		If $\Delta\ge1$, minimizing over $S$ in Theorem~\ref{sorted} with
		unrestricted unit costs gives
		\[
		r_R(G)\ge n+1-\Gamma-p(\Delta-1)
		\ge n-\frac{(\Gamma-1)(\Delta+1)}2.
		\]
		The last inequality uses $p\le(\Gamma-1)/2$. Since $r_R(G)$ is a
		positive integer, the ceiling bound follows. If $\Delta=0$, then
		$\Gamma=n$ and $k(S)=1+s$, with minimum two at $s=1$.
		
		For $S=\{x\}$, we have $k(S)=b_x$. Restricting the minimum in
		Theorem~\ref{sorted} to singletons gives the incident cost bound.
		With all nonedges permitted, $b_x\le n-1-\deg_G(x)$ since
		$\Gamma\ge3$. At unit cost, minimizing $b_x$ gives
		$n+2-\Gamma-\Delta$.
		
		If reinforcement is feasible, every successful set costs at least
		$c_{\min}r_R(G;A)$, while a successful set of minimum cardinality
		costs at most $c_{\max}r_R(G;A)$. Otherwise all three terms in the
		comparison are $+\infty$ since the costs are positive. The final
		inequality follows from $r_R(G;A)\ge r_R(G)$.
	\end{proof}
	
	\begin{corollary}\label{cor:incident-bound}
		Suppose $h=r_R(G;A)<+\infty$. Write $a=|A|$ and list the permitted
		costs as $c_1\le\cdots\le c_a$. Then $h\le\min\{a,n+1-\Gamma+p\}$ and
		\[
		\sum_{i=1}^{h}c_i\le\rho_R(G;A,c)\le\sum_{i=a-h+1}^{a}c_i.
		\]
	\end{corollary}
	\begin{proof}
		By Theorem~\ref{sorted}, feasibility yields a successful set of $k(S)$ edges for some admissible $S$. Since $|N_G[S]|\ge |S|$, we have $h\le k(S)\le n+1-\Gamma+p$, and $h\le a$. Every successful set contains at least $h$ edges. A successful set
		of exactly $h$ edges costs at most the sum of the $h$ largest costs.
	\end{proof}
	
	\begin{remark}[Sharpness]
		Let $G$ consist of three isolated vertices and permit exactly two
		edges of costs $\alpha,\beta>0$. Here $\Gamma=3$ and $h=a=2$.
		A single edge leaves an isolated vertex and a component of order two,
		whose Roman domination numbers sum to $3$. Adding both edges gives
		a universal vertex. Thus both bounds in Corollary~\ref{cor:incident-bound} equal $\alpha+\beta$.
		
		For a connected example, take $G=C_6$ with all nonedges permitted.
		Then $\Gamma=4$, $p=1$ and the ceiling lower bound is $2$. The upper bound in
		Theorem~\ref{thm:general-bounds} is also $2$. Adding two nonedges
		with a common endpoint raises its degree to $4$, whereas adding two
		disjoint nonedges gives maximum degree $3<4$. By
		\eqref{eq:small-degree} with $t=3$, only the former pair lowers
		$\gamma_R$. Since costs are positive and at least two edges are
		required, $\rho_R(G;A,c)=c_1+c_2$ if and only if some pair of
		nonedges of costs $c_1$ and $c_2$ shares an endpoint.
	\end{remark}
	
	\subsection{Extremal cardinalities of inclusion-minimal reinforcements}
	\label{sec:reinforcement-spread}
	Suppose $\Gamma=\gamma_R(G)>2$ and $\mathcal F_R(G;A)\ne\varnothing$.
	Let
	\[
		\mathcal M_R(G;A)=
		\{F\in\mathcal F_R(G;A):
		F'\notin\mathcal F_R(G;A)\text{ for every }F'\subsetneq F\}.
	\]
	Thus $\mathcal M_R(G;A)$ consists of all inclusion-minimal successful
	sets. Since every successful set contains an inclusion-minimal successful
	set, $r_R(G;A)=\min_{F\in\mathcal M_R(G;A)}|F|$.

	\begin{definition}[Upper Roman reinforcement number and spread]
		For a feasible pair $(G,A)$ with $\gamma_R(G)>2$, define
		\[
			u_R(G;A)=\max_{F\in\mathcal M_R(G;A)}|F|,
			\qquad
			s_R(G;A)=u_R(G;A)-r_R(G;A).
		\]
		For $A=E(\overline G)$, write $u_R(G)$ and $s_R(G)$.
	\end{definition}

	\begin{proposition}\label{prop:spread-cost}
		Every $F\in\mathcal M_R(G;A)$ is the unique minimum-cost
		reinforcement for some positive cost function on $A$.
		Consequently, $s_R(G;A)=0$ if and only if, for every
		$c:A\to\mathbb R_{>0}$, every minimum-cost reinforcement
		has cardinality $r_R(G;A)$.
	\end{proposition}
	\begin{proof}
		Given $F\in\mathcal M_R(G;A)$, set $c(e)=1$ for $e\in F$
		and $c(e)=|F|+1$ for $e\in A\setminus F$. Any successful set
		distinct from $F$ contains an edge outside $F$, since no proper
		subset of $F$ is successful. Its cost is therefore at least
		$|F|+1>c(F)$, where $c(F)=\sum_{e\in F}c(e)=|F|$.

		If $s_R(G;A)=0$, every inclusion-minimal successful set has
		cardinality $r_R(G;A)$. Positive costs make every minimum-cost
		set inclusion-minimal, giving the forward implication.
		If $s_R(G;A)>0$, choose an inclusion-minimal set of cardinality
		$u_R(G;A)>r_R(G;A)$ and use the preceding cost assignment.
	\end{proof}

	\begin{theorem}[Sharp bound on reinforcement spread]\label{thm:spread}
		Let $G$ be a connected graph of order $n$ with
		$\Gamma=\gamma_R(G)>2$, and suppose $\mathcal F_R(G;A)\ne\varnothing$.
		Then
		\[
			1\le r_R(G;A)\le u_R(G;A)
			\le n-\Gamma+\left\lfloor\frac{\Gamma-1}{2}\right\rfloor
			\le n-2.
		\]
		In particular,
		\[
			0\le s_R(G;A)\le n-3.
		\]
		The bound $n-3$ is attained by a tree of every order $n\ge5$
		with all nonedges permitted.
	\end{theorem}
	\begin{proof}
		Let $F\in\mathcal M_R(G;A)$. By Corollary~\ref{cor:star-forest},
		there exists a set $S$ with
		$1\le |S|\le\lfloor(\Gamma-1)/2\rfloor$ such that
		$|F|=n+1-\Gamma+2|S|-|N_G[S]|$. Since $\Gamma\le n$, the set
		$S$ is a nonempty proper subset of $V(G)$. Connectivity gives
		$|N_G[S]|\ge |S|+1$, so
		\[
			|F|\le n-\Gamma+|S|
			\le n-\Gamma+\left\lfloor\frac{\Gamma-1}{2}\right\rfloor
			\le n-2.
		\]
		Taking the maximum and using $r_R(G;A)\ge1$ gives both bounds.

		For sharpness, obtain $T$ by subdividing one edge $vz$ of
		$K_{1,n-2}$, where $v$ is the center and $z$ is a leaf.
		The resulting tree has order $n$, and $v$ has degree $n-2$
		with $z$ as its unique nonneighbor. Labeling $v$ by $2$,
		$z$ by $1$ and all other vertices by $0$ gives weight three.
		No vertex is universal, so $\gamma_R(T)=3$.
		With all nonedges permitted, adding $vz$ makes $v$ universal
		and gives $r_R(T)=1$.

		Choose a leaf $x$ adjacent to $v$ and let $F_x$ consist of all
		$n-2$ missing edges incident with $x$. Then $x$ is universal
		in $T+F_x$. For any proper subset $F'\subsetneq F_x$, the vertex
		$x$ is not universal in $T+F'$. The degree of $v$ remains $n-2$,
		and each other vertex has degree at most three, since its original
		degree was at most two and it gains at most one edge.
		As $n\ge5$, no vertex is universal in $T+F'$.
		A graph of order at least three admits a Roman dominating
		function of weight two exactly when it has a universal vertex.
		Thus $F_x$ is inclusion-minimal successful. It follows that
		$u_R(T)=n-2$ and $s_R(T)=n-3$.
	\end{proof}

	\subsection{Small Roman domination numbers}
	
	For a graph $J$ of order $m$ and $t\in\{2,3\}$ with $t<m$,
	\begin{equation}\label{eq:small-degree}
		\gamma_R(J)\le t \quad\Longleftrightarrow\quad \Delta(J)\ge m+1-t.
	\end{equation}
	Indeed, a Roman dominating function of weight at most $t<m$ has a zero and hence a vertex labeled $2$. Since $t\le3$, this vertex is unique and at most $t-2$ vertices have label $1$. Every nonneighbor of the vertex labeled $2$ must have label $1$. Conversely, assigning $2$ to a vertex of degree at least $m+1-t$, $1$ to its nonneighbors and $0$ to its neighbors gives weight at most $t$.
	
	\begin{theorem}[Small Roman domination numbers]\label{thm:small-roman}
		Let $Q$ be a graph of order $m$ with $\Gamma=\gamma_R(Q)\in\{3,4\}$,
		$A\subseteq E(\overline Q)$ and $c:A\to\mathbb R_{>0}$. For $x\in V(Q)$, put
		\[
		A_Q(x)=\{e\in A:x\in e\},\qquad k_x=m+2-\Gamma-\deg_Q(x).
		\]
		Let $\tau_{k_x}(x)$ be the sum of the $k_x$ least costs in $A_Q(x)$,
		with value $+\infty$ if $|A_Q(x)|<k_x$. Then
		\[
		\rho_R(Q;A,c)=\min_{x\in V(Q)}\tau_{k_x}(x).
		\]
		In particular, if all missing edges are permitted at unit cost, then
		\[
		r_R(Q)=
		\begin{cases}
			m-1-\Delta(Q),&\Gamma=3,\\
			m-2-\Delta(Q),&\Gamma=4.
		\end{cases}
		\]
	\end{theorem}
	\begin{proof}
		The all-ones function gives $\Gamma\le m$. Applying \eqref{eq:small-degree}
		with $t=\Gamma-1$ to $Q$ gives $k_x\ge1$ for every $x$.
		For $F\subseteq A$, the graph $Q+F$ also has order $m$, so the same criterion gives
		\[
		\gamma_R(Q+F)<\Gamma
		\quad\Longleftrightarrow\quad
		|F\cap A_Q(x)|\ge k_x \text{ for some }x\in V(Q).
		\]
		For a fixed $x$, positivity of the costs makes the least cost of meeting
		this condition equal to $\tau_{k_x}(x)$. If no vertex has enough permitted
		edges, reinforcement is infeasible. Otherwise, minimizing over $x$ gives
		the stated minimum. With unrestricted unit costs, each vertex has
		$m-1-\deg_Q(x)\ge k_x$ available edges, so the minimum is
		$m+2-\Gamma-\Delta(Q)$.
	\end{proof}
	
	For $\Gamma=3$, every missing edge incident with the chosen vertex must
	be added to make it universal. For $\Gamma=4$, one nonneighbor may remain.
	\subsection{Graphs with reinforcement number equal to maximum degree}
	
	Let $G$ be connected, $\Delta=\Delta(G)\ge2$ and $\Gamma\ge4$.
	By Jafari Rad and Krzywkowski~\cite[Theorem~7]{jk}, $r_R(G)=\Delta$
	exactly when some minimum Roman dominating function uses only labels
	$0$ and $2$ and the closed neighborhoods of the vertices labeled $2$
	partition $V(G)$ into sets of size $\Delta+1$.
	
	\begin{theorem}\label{thm:delta-price}
		Suppose $r_R(G)=\Delta$ under the preceding hypotheses. Write
		$q=\Gamma/2$ and let $\mathcal S$ consist of the $(q-1)$-sets
		of vertices of degree $\Delta$ with pairwise disjoint closed
		neighborhoods. Put
		\[
		P=\min_{S\in\mathcal S}\sum_{j=1}^{\Delta}d_j(S).
		\]
		Then $P$ is the least cost of a successful set of exactly $\Delta$
		permitted edges. For nonempty $A$,
		\[
		\min\{P,(\Delta+1)c_{\min}\}\le\rho_R(G;A,c)\le P.
		\]
		In particular, $\rho_R(G;A,c)=\Delta c_{\min}$ if and only if
		some $S\in\mathcal S$ admits edges of price $c_{\min}$ from $S$
		to at least $\Delta$ distinct vertices of $D(S)$.
		If all nonedges are permitted, then
		\[
		\Delta c_{\min}\le\rho_R(G;A,c)\le\Delta c_{\max},
		\qquad
		\frac{c_{\max}}{c_{\min}}\le1+\frac1\Delta
		\ \Longrightarrow\ \rho_R(G;A,c)=P.
		\]
	\end{theorem}
	\begin{proof}
		The cited partition has $q$ blocks, so $q$ is an integer,
		$n=q(\Delta+1)$ and deleting one center leaves a member of
		$\mathcal S$. For $1\le s=|S|\le q-1$, substitution gives
		\[
		k(S)=\Delta+(q-1-s)(\Delta-1)
		+\bigl(s(\Delta+1)-|N_G[S]|\bigr).
		\]
		Both extra terms are nonnegative. Since $\Delta\ge2$, equality
		$k(S)=\Delta$ holds exactly for $S\in\mathcal S$.
		
		Every successful set of $\Delta$ edges is inclusion-minimal since
		$r_R(G)=\Delta$. By Corollary~\ref{cor:star-forest} it joins a set
		$S$ with $k(S)=\Delta$ to $\Delta$ distinct vertices of $D(S)$.
		Conversely, any such choice leaves precisely one of the $\Delta+1$
		vertices of $D(S)$ uncovered. Label it $1$, assign $2$ to $S$ and
		$0$ elsewhere. The resulting weight is $2q-1$ and every zero has
		a neighbor in $S$. Choosing the cheapest connections gives $P$.
		
		Every larger successful set costs at least $(\Delta+1)c_{\min}$.
		Thus equality at $\Delta c_{\min}$ requires and suffices that all
		$\Delta$ chosen edges have minimum price. With all nonedges permitted,
		$P\le\Delta c_{\max}$, which is at most $(\Delta+1)c_{\min}$
		under the stated price ratio.
	\end{proof}
	
	\paragraph{Sharpness of the price ratio.}
	For $d\ge3$, take two disjoint stars $K_{1,d}$ and join one leaf
	of the first to $d-2$ leaves of the second. The resulting graph has
	order $2d+2$ and maximum degree $d$. Only the two centers have
	degree $d$. Their closed neighborhoods partition the vertex set, so
	assigning both centers $2$ and all other vertices $0$ gives weight
	four. Since $d<2d$, \eqref{eq:small-degree} excludes weight at most
	three. Hence $r_R=d$ by Theorem~\ref{thm:small-roman}.
	Permit all nonedges and give those incident with a center price
	$M>1+1/d$, all others price one. Then $P=dM$. The selected leaf of
	the first star now has degree $d-1$ and exactly $d+1$ nonneighbors
	other than the opposite center. Joining it to these vertices raises
	its degree to $2d$, so $\rho_R=d+1<dM$ by
	Theorem~\ref{thm:delta-price}. Thus the ratio cannot be increased
	for any $d\ge3$.

	\section{Exact values for special graph families}
	\subsection{Complete multipartite and complete bipartite graphs}
	
	Let $G=K_{n_1,\ldots,n_t}$ have partite sets $X_1,\ldots,X_t$,
	where $t\ge2$ and $1\le n_1\le\cdots\le n_t$.
	For $x\in X_i$, put $p(x)=n_i$. Every nonedge lies within a part,
	so the $p(x)-1$ nonneighbors of $x$ are precisely the other vertices
	of $X_i$. Let $\tau_j(x)$ be the sum of the $j$ least costs of
	permitted edges incident with $x$, with $\tau_j(x)=+\infty$ if
	fewer than $j$ such edges are permitted.
	
	\begin{theorem}\label{thm:multipartite-cost}
		For every $A\subseteq E(\overline G)$ and $c:A\to\mathbb R_{>0}$,
		\[
		\boxed{\rho_R(G;A,c)=
			\begin{cases}
				0,&n_1=1,\\[2pt]
				\displaystyle\min_{x\in V(G)}\tau_{p(x)-1}(x),&n_1=2,\\[5pt]
				\displaystyle\min_{x\in V(G)}\tau_{p(x)-2}(x),&n_1\ge3.
		\end{cases}}
		\]
	\end{theorem}
	\begin{proof}
		Let $N=\sum_{i=1}^t n_i$. Since $\deg_G(x)=N-p(x)$, we have
		$\Delta(G)=N-n_1$. By Ebadi and PushpaLatha~\cite[Proposition~10]{ebadi2010},
		\[
		\Gamma=\gamma_R(G)=
		\begin{cases}
			2,&n_1=1,\\
			3,&n_1=2,\\
			4,&n_1\ge3.
		\end{cases}
		\]
		Indeed, a singleton part gives a universal vertex. If $n_1=2$,
		then $N\ge4$ and $\Delta(G)=N-2$, so \eqref{eq:small-degree}
		gives $\Gamma=3$. If $n_1\ge3$, the same criterion excludes weight
		at most three. Two vertices in distinct parts, each labeled $2$,
		support all remaining vertices labeled $0$.
		
		For $\Gamma=2$ the boundary convention applies. Otherwise,
		Theorem~\ref{thm:small-roman} gives the required number of new
		edges at $x$ as
		\[
		k_x=N+2-\Gamma-\deg_G(x)=p(x)+2-\Gamma.
		\]
		Substituting $\Gamma=3$ and $\Gamma=4$ gives the two minima.
	\end{proof}
	
	\paragraph{Evaluation without sorting.}
	Let $f(x)=p(x)-1-|A_G(x)|$ count the forbidden nonedges at $x$.
	For $n_1=2$, a vertex contributes a finite cost exactly when
	$f(x)=0$, and all permitted edges at $x$ are required.
	For $n_1\ge3$, a vertex contributes a finite cost exactly when
	$f(x)\le1$. If $f(x)=1$, all permitted edges at $x$ are required.
	If $f(x)=0$, omit one most expensive incident edge.
	Thus the count, sum and maximum of incident costs suffice at each
	vertex. If no vertex qualifies, the minimum is $+\infty$.
	
	\begin{corollary}[Ebadi and PushpaLatha~{\cite[Theorem~11]{ebadi2010}}]
		\label{cor:multipartite-unit}
		With unrestricted unit costs,
		\[
		r_R(K_{n_1,\ldots,n_t})=
		\begin{cases}
			0,&n_1=1,\\
			1,&n_1=2,\\
			n_1-2,&n_1\ge3.
		\end{cases}
		\]
	\end{corollary}
	\begin{proof}
		For $1\le j\le p(x)-1$, we have $\tau_j(x)=j$.
		Since $\min_{x\in V(G)}p(x)=n_1$, the two minima in
		Theorem~\ref{thm:multipartite-cost} equal $n_1-1=1$ when $n_1=2$
		and $n_1-2$ when $n_1\ge3$. The singleton case is unchanged.
	\end{proof}
	
	\paragraph{Complete bipartite graphs.}
	Let $G=K_{m,n}$ have parts $X,Y$ of sizes $m\le n$.
	For a part $Z$ and $1\le j<|Z|$, put
	$T_j(Z)=\min_{x\in Z}\tau_j(x)$, using the incident costs of
	Theorem~\ref{thm:small-roman}. Specializing the required edge counts
	in Theorem~\ref{thm:multipartite-cost} to the two parts gives
	\[
	\rho_R(K_{m,n};A,c)=
	\begin{cases}
		0,&m=1,\\
		\min\{T_1(X),T_{n-1}(Y)\},&m=2,\\
		\min\{T_{m-2}(X),T_{n-2}(Y)\},&m\ge3.
	\end{cases}
	\]
	In particular, $r_R(K_{m,n})$ is $0$ for $m=1$, $1$ for $m=2$,
	and $m-2$ for $m\ge3$.
	
	\paragraph{Example.}
	In $K_{2,4}$, permit every nonedge. Give the unique pair in $X$
	cost $5$ and each pair in $Y$ cost $1$. Then $T_1(X)=5$ and
	$T_3(Y)=3$. Adding the three edges from any fixed vertex of $Y$
	to the other vertices of $Y$ makes it universal. Thus
	$\rho_R(K_{2,4};A,c)=3$, whereas the only successful single edge
	costs $5$.
	
	\subsection{Book graphs}
	In this subsection, $B_n$ denotes the square-page book: $n$ copies of $C_4$ sharing one common edge, following the convention in \cite{alikhani2016books}. For $n\geq2$, let
	\[
	V(B_n)=\{u,v\}\cup\{x_i,y_i:1\leq i\leq n\},\qquad
	E(B_n)=\{uv\}\cup\{ux_i,x_iy_i,y_iv:1\leq i\leq n\}.
	\]
	Thus $B_n$ has order $2n+2$ and spine $uv$.
	\begin{corollary}[Cost-constrained reinforcement of square-page books]
		For every $n\geq2$, $\gamma_R(B_n)=4$, and for every permitted set $A\subseteq E(\overline{B_n})$ and positive edge-cost function $c:A\to\mathbb{R}_{>0}$,
		\[
		\boxed{\rho_R(B_n;A,c)=\min_{x\in V(B_n)}\tau_{k_x}(x).}
		\]
		Here $k_u=k_v=n-1$ for the spine vertices, while $k_{x_i}=k_{y_i}=2n-2$ for each page vertex.
	\end{corollary}
	\begin{proof}
		Label $u$ and $v$ by $2$ and all page vertices by $0$, giving $\gamma_R(B_n)\leq4$. Its order is $m=2n+2$ and its maximum degree is $n+1<2n=m-2$ for $n\geq2$. Equation~\eqref{eq:small-degree} with $t=3$ shows that no labeling of weight at most $3$ is possible. Thus $\gamma_R(B_n)=4$.
		
		Apply Theorem~\ref{thm:small-roman}. Since each spine vertex has degree $n+1$ and each page vertex has degree $2$, the required numbers of incident added edges are $2n-(n+1)=n-1$ and $2n-2$, respectively. This gives the stated formula.
	\end{proof}
	
	\begin{corollary}[Unrestricted unit-cost square-page books]
		For every $n\geq2$,
		\[
		\rho_R(B_n;E(\overline{B_n}),\mathbf{1})=r_R(B_n)=n-1.
		\]
	\end{corollary}
	\begin{proof}
		When all missing edges are permitted at unit cost, $\tau_{k_x}(x)=k_x$. The minimum is attained at either spine vertex, for which $k_x=n-1$; every page vertex has $k_x=2n-2\geq n-1$. The preceding corollary gives the claimed value.
	\end{proof}
	
	\subsection{A cost-sensitive example on \texorpdfstring{$P_4$}{P4}}
	Write $P_4=v_1v_2v_3v_4$.
	Let $G=P_4$ and suppose the two permitted nonedges are $A=\{v_1v_4,v_2v_4\}$, with costs $c(v_1v_4)=1$ and $c(v_2v_4)=3$.
	
	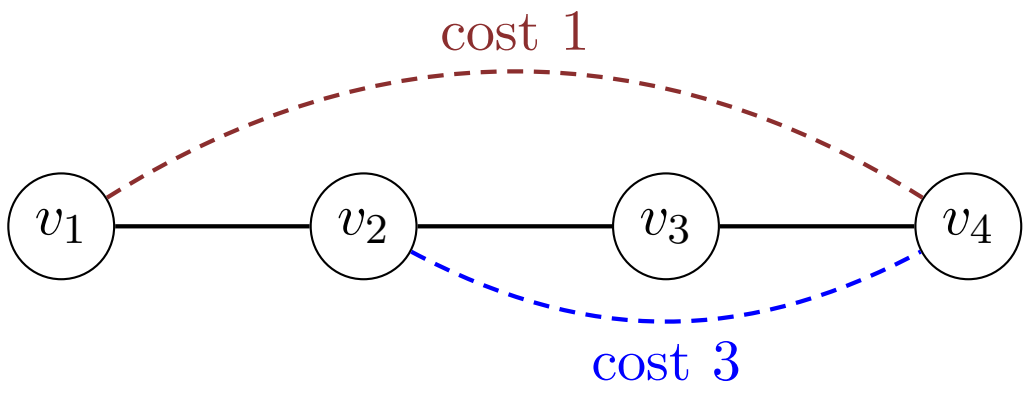
\begin{figure}[ht]
		\centering
		\begin{tikzpicture}[
			vertex/.style={circle,draw,minimum size=7mm,inner sep=1pt},
			candidate/.style={densely dashed,thick}
			]
			\node[vertex] (v1) at (0,0) {$v_1$};
			\node[vertex] (v2) at (2,0) {$v_2$};
			\node[vertex] (v3) at (4,0) {$v_3$};
			\node[vertex] (v4) at (6,0) {$v_4$};
			\draw[thick] (v1)--(v2)--(v3)--(v4);
			\draw[candidate,romanred,bend left=32] (v1) to node[above] {cost $1$} (v4);
			\draw[candidate,blue,bend right=28] (v2) to node[below] {cost $3$} (v4);
		\end{tikzpicture}
		\caption{The two permitted nonedges for $P_4$, with their costs.}
	\end{figure}
	
	Labeling $v_2$ by $2$, $v_4$ by $1$ and the other vertices by $0$ gives weight three. Since $P_4$ has no universal vertex, $\gamma_R(P_4)=3$. Adding only $v_1v_4$ creates $C_4$, whose Roman domination number remains $3$: labeling $v_2$ by $2$, $v_4$ by $1$, and $v_1,v_3$ by $0$ gives weight $3$, while a weight-two Roman dominating function would require a universal vertex. Adding $v_2v_4$ makes $v_2$ universal, reducing the Roman domination number to $2$.
	
	\[
	\begin{array}{c|c|c|c}
		F & \sum_{e\in F}c(e) & \gamma_R(P_4+F) & \text{Does it lower }\gamma_R?\\
		\hline
		\varnothing & 0 & 3 & \text{No}\\
		\{v_1v_4\} & 1 & 3 & \text{No}\\
		\{v_2v_4\} & 3 & 2 & \text{Yes}\\
		\{v_1v_4,v_2v_4\} & 4 & 2 & \text{Yes}
	\end{array}
	\]
	The definition takes the least total cost among the sets that do lower $\gamma_R$. The successful costs are $3$ and $4$, so
	\[
	\rho_R(P_4;A,c)=\min\{3,4\}=3.
	\]

	\section{An illustrative network augmentation}
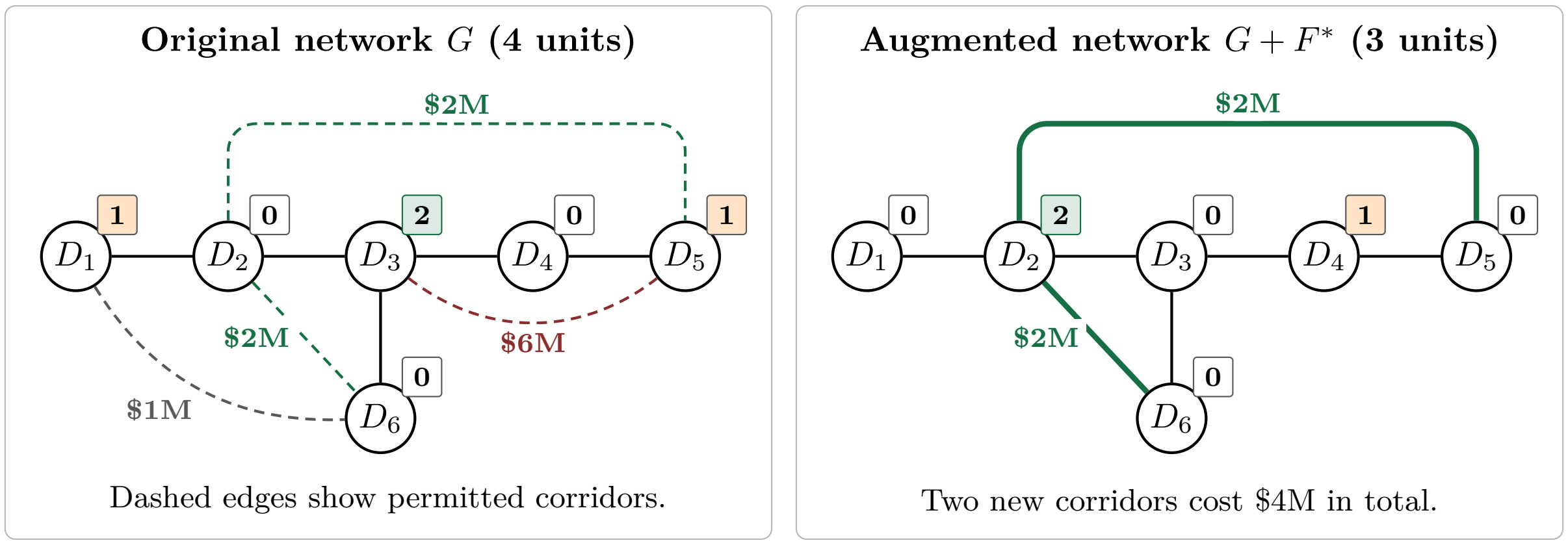
\begin{figure}[htbp]
		\centering
		\definecolor{emgreen}{HTML}{167044}
		\begin{tikzpicture}[
			panel/.style={draw=black!28,rounded corners=3pt},
			district/.style={circle,draw,thick,minimum size=7mm,inner sep=0pt,font=\small},
			badge/.style={rounded corners=1pt,draw=black!65,fill=white,
				font=\scriptsize\bfseries,minimum size=4mm,inner sep=0pt},
			unit0/.style={badge},unit1/.style={badge,fill=orange!22},
			unit2/.style={badge,draw=emgreen,fill=emgreen!15},
			price/.style={font=\scriptsize\bfseries,inner sep=2pt,fill=white},
			candidate/.style={thick,densely dashed}]
			\foreach \side/\shift/\units/\titletext in {
				0/0/{1,0,2,0,1,0}/{Original network $G$ (4 units)},
				1/8.05/{0,2,0,1,0,0}/{Augmented network $G+F^*$ (3 units)}}{
				\begin{scope}[xshift=\shift cm]
					\draw[panel] (-.72,-2.88) rectangle (7.08,2.55);
					\node[font=\small\bfseries] at (3.18,2.18) {\titletext};
					\foreach \i/\x in {1/0,2/1.55,3/3.10,4/4.65,5/6.20}
					\node[district] (v\i) at (\x,0) {$D_{\i}$};
					\node[district] (v6) at (3.10,-1.65) {$D_6$};
					\draw[thick] (v1)--(v2)--(v3)--(v4)--(v5) (v3)--(v6);
					\ifnum\side=0
					\tikzset{link/.style={candidate,emgreen}}
					\draw[candidate,black!65] (v1) to[bend right=30]
					node[price,below left] {\$1M} (v6);
					\draw[candidate,romanred] (v3) to[bend right=38]
					node[price,below] {\$6M} (v5);
					\node[font=\footnotesize] at (3.18,-2.48) {Dashed edges show permitted corridors.};
					\else
					\tikzset{link/.style={ultra thick,emgreen}}
					\node[font=\footnotesize] at (3.18,-2.48) {Two new corridors cost \$4M in total.};
					\fi
					\draw[link,rounded corners=8pt] (v2.north)--(1.55,1.35)
					--node[price,above] {\$2M} (6.20,1.35)--(v5.north);
					\draw[link] (v2)--node[price,left=2pt] {\$2M} (v6);
					\foreach \u [count=\i] in \units {
						\node[unit\u,anchor=center] at ([xshift=12pt,yshift=12pt]v\i.center) {\u};
					}
				\end{scope}
			}
		\end{tikzpicture}
		\caption{Six-district response network. The boxed numbers give the units
			stationed at each district. Adding $D_2D_5$ and $D_2D_6$ at a total
			cost of \$4M reduces the minimum fleet from four units to three.}
		\label{fig:emergency-example}
	\end{figure}

	In a static district network, an edge represents direct access between two districts. A district with no local unit requires an adjacent district with two units. Corridor costs are paid once. The model imposes no travel-time or simultaneous-demand constraints.
	Consider the six-district network $G$ of order $m=6$ shown in Figure~\ref{fig:emergency-example} (left), where $V(G)=\{D_1,\dots,D_6\}$ and $E(G)=\{D_1D_2,D_2D_3,D_3D_4,D_4D_5,D_3D_6\}$. Because $\Delta(G)=\deg_G(D_3)=3<m-2=4$, \eqref{eq:small-degree} with $t=3$ implies $\gamma_R(G)\ge 4$. Stationing two units at $D_3$ and one unit each at $D_1$ and $D_5$ achieves weight $4$, so $\gamma_R(G)=4$.
	
	Suppose the permitted corridors are $A=\{D_1D_6,D_2D_5,D_2D_6,D_3D_5\}$ with costs (in millions of dollars)
	\[
	c(D_1D_6)=1,\qquad c(D_2D_5)=2,\qquad c(D_2D_6)=2,\qquad c(D_3D_5)=6.
	\]

	By Theorem~\ref{thm:small-roman}, a decrease requires a vertex of degree at least four. Only $D_2$ and $D_3$ can reach this degree using permitted edges. The former requires both $D_2D_5$ and $D_2D_6$, whereas the latter requires $D_3D_5$ alone. Hence
	\[
	 r_R(G;A)=1,\qquad \rho_R(G;A,c)=\min\{2+2,6\}=4.
	\]
	The least expensive corridor, $D_1D_6$, belongs to neither inclusion-minimal solution. The two-edge optimum supports the labeling with $2$ at $D_2$, $1$ at $D_4$ and $0$ elsewhere. The two inclusion-minimal solutions differ in cardinality by one, so $s_R(G;A)=1$.

	\section{Conclusions and open problems}
	The star-forest characterization restricts the form of every inclusion-minimal reinforcement. Its cardinality depends on the closed neighborhood of the vertices labeled $2$. The following questions concern the variation of that cardinality and the effect of changing the prices or the required decrease. Throughout, $\Gamma=\gamma_R(G)>2$.

	\begin{enumerate}[label=\textbf{Problem \arabic*.},leftmargin=*,itemsep=0.8em]
	\item \emph{Zero reinforcement spread.}
	Characterize the connected graphs $G$ for which $u_R(G)=r_R(G)$. By Proposition~\ref{prop:spread-cost}, these are precisely the graphs for which every minimum-cost reinforcement has minimum cardinality under every positive price assignment on $E(\overline G)$.

	\item \emph{Prescribed maximum degree.}
	For each pair $n,d$ for which the class below is nonempty, determine
	\[
	S_R(n,d)=\max\{s_R(G):G\text{ connected},\ |V(G)|=n,\ \Delta(G)=d,\ \gamma_R(G)>2\}
	\]
	and characterize all extremal graphs. Theorem~\ref{thm:spread} gives $S_R(n,n-2)=n-3$ for $n\ge5$. What is the maximum for $2\le d\le n-3$?

	\item \emph{Critical price ratios.}
	For a feasible pair $(G,A)$, let $\kappa_R(G;A)$ be the supremum of all $K\ge1$ such that every positive cost function with $c_{\max}/c_{\min}\le K$ admits a minimum-cost reinforcement of cardinality $r=r_R(G;A)$. Since $r c_{\max}\le(r+1)c_{\min}$ when $K=1+1/r$, we have $\kappa_R(G;A)\ge1+1/r$. Determine the exact threshold for trees and complete multipartite graphs. Characterize the pairs attaining the lower bound.

	\item \emph{Spectral bounds.}
	For a connected $d$-regular graph $G$ of order $n$, put $\eta_s=s(d+1)-M_s(G)$. Corollary~\ref{cor:unit-formula} gives
	\[
	r_R(G)=\min_{1\le s\le\lfloor(\Gamma-1)/2\rfloor}
	\{n+1-\Gamma-s(d-1)+\eta_s\}.
	\]
	Find sharp bounds on $\eta_s$ in terms of the adjacency eigenvalues that improve the degree bounds for $r_R(G)$. Determine the equality cases for strongly regular graphs.

	\item \emph{Prescribed decreases.}
	For $1\le q\le\Gamma-2$, let
	\[
	C_q=\min\left\{\sum_{e\in F}c(e):F\subseteq A,\ 
	\gamma_R(G+F)\le\Gamma-q\right\},
	\qquad C_0=0,
	\]
	with an empty minimum equal to $+\infty$. Thus $C_1=\rho_R(G;A,c)$. Characterize the graphs for which the increments $C_q-C_{q-1}$ are nondecreasing under unrestricted unit costs. Which restrictions on permissions and prices preserve this property over the finite part of the sequence?
	\end{enumerate}

\end{document}